\documentclass[11pt,twoside,a4paper,reqno]{amsart}
\pdfoutput=1

\usepackage[english]{babel}
\usepackage[T1]{fontenc}
\usepackage[utf8]{inputenc}
\usepackage{amsmath,amssymb,mathtools,amscd}
\usepackage{enumitem}
\usepackage{xcolor}
\definecolor{mymauve}{rgb}{0.4,0,1}
\usepackage[hidelinks,hypertexnames=false]{hyperref}
\hypersetup{
  colorlinks   = true,
  urlcolor     = blue,
  linkcolor    = blue,
  citecolor    = mymauve
}
\usepackage{amsthm}
\usepackage[margin=1in]{geometry}
\theoremstyle{plain}
\newtheorem{theorem}{Theorem}[section]
\newtheorem{maintheorem}{Theorem}
\newtheorem{maincorollary}[maintheorem]{Corollary}

\newtheorem{proposition}[theorem]{Proposition}
\newtheorem{lemma}[theorem]{Lemma}
\newtheorem*{conjecture}{Relative generalized Andrews--Curtis conjecture}
\theoremstyle{remark}
\newtheorem{remark}[theorem]{Remark}

\newcommand{\Z}{\mathbb Z}
\newcommand{\Ft}{\mathbb Z/2}
\newcommand{\R}{\mathbb R}
\newcommand{\cG}{\mathcal G}
\newcommand{\cM}{\mathcal M}
\newcommand{\cN}{\mathcal N}
\newcommand{\Sth}{S^3}
\newcommand{\one}{\mathbf 1}
\newcommand{\bw}{\mathbf w}
\newcommand{\bW}{\mathbf W}
\newcommand{\bV}{\mathbf V}
\newcommand{\qi}{\mathbf i}
\newcommand{\qj}{\mathbf j}

\newcommand{\ncl}[1]{\langle\!\langle #1\rangle\!\rangle}
\newcommand{\pres}[2]{\langle #1 \mid #2\rangle}
\newcommand{\ab}{\mathrm{ab}}
\newcommand{\Hom}{\operatorname{Hom}}
\newcommand{\SO}{\operatorname{SO}}

\newcommand{\re}{\operatorname{Re}}
\newcommand{\tr}{\operatorname{tr}}

\let\emptyset\varnothing

\title{Counterexamples to the relative Andrews--Curtis conjecture}
\author[I. Sadofschi Costa]{Iv\'an Sadofschi Costa}
\address{Departamento de Matem\'atica - IMAS\\
 FCEyN, Universidad de Buenos Aires. Buenos Aires, Argentina.}
\email{isadofschi@dm.uba.ar}

\subjclass[2020]{
  57M07, 
  57Q10, 
  20F05, 
  57M05, 
  68V20
}

\keywords{Andrews--Curtis conjecture, $2$-complexes, simple-homotopy equivalences, normal generation, representations in $\mathrm{SU}(2)$, formalization of mathematics}

\begin{document}

\begin{abstract}
We construct finite contractible $2$-complexes $X_1$ and $X_2$ with a common subcomplex $L$,
such that each $X_i \setminus L$ consists of two open $2$-cells
and there is no $3$-deformation from $X_1$ to $X_2$ relative to $L$, although there is such a $4$-deformation.
This disproves the relative generalized Andrews--Curtis conjecture.
The fundamental group of $L$ is the free product of two copies of the group of the figure-eight knot.
Our construction also shows that this group does not satisfy the generalized Andrews--Curtis conjecture of Borovik, Lubotzky and Myasnikov.
The Andrews--Curtis conjecture itself remains open.
\end{abstract}

\maketitle

\section{Introduction}

Let $K$ and $K'$ be finite connected CW complexes with a common subcomplex $L$,
and let $n$ be the maximal dimension of the cells outside $L$.
A \emph{deformation} from $K$ to $K'$ is a finite sequence of elementary expansions and collapses;
it is an \emph{$m$-deformation} if all cells involved have dimension at most $m$.
Let $f\colon K\to K'$ be a simple-homotopy equivalence which is the identity on $L$.
If $n\neq2$, then $f$ is homotopic relative to $L$ to an $(n+1)$-deformation which leaves $L$ fixed.
For $n=0$ this is trivial, and for $n\ge 3$ it is a theorem of Wall \cite{Wall}.
For $n=1$ it was proved by Metzler \cite{Metzler79} if $L$ is connected,
and by Wall \cite{Wall80} in general. The remaining case is the following statement,
which was named by Hog-Angeloni and Metzler \cite[pp.~45--46]{HAM93a}.

\begin{conjecture}
Let $K$ and $K'$ be finite connected CW complexes with a common subcomplex $L$, such that the cells outside $L$ have dimension at most $2$. Let $f\colon K\to K'$
be a simple-homotopy equivalence which is the identity on $L$. Then $f$ is homotopic
relative to $L$ to a $3$-deformation which leaves $L$ fixed.
\end{conjecture}

As noted in \cite[p.~46]{HAM93a}, one can also drop the requirement that the deformation is homotopic to $f$.
The conjecture is stated in this weaker form in \cite[p.~27]{HAM18}.
Already the weaker form implies the generalized Andrews--Curtis conjecture $(AC')$,
that simple-homotopy equivalent finite $2$-complexes are related by a $3$-deformation,
which in turn implies that every finite contractible $2$-complex $3$-deforms to a point.
The last statement is the stable form of the conjecture of Andrews and Curtis \cite{AC}.

Several possible counterexamples to the relative conjecture, with one free $2$-cell,
are discussed by Hog-Angeloni and Metzler in \cite[p.~379]{HAM93}, \cite{HAM06} and \cite[\S2.3]{HAM18}.
In their examples, as in ours, $L$ contains $2$-cells.
For some of them it is proved that there is no $3$-deformation relative to $L$
if no new generators may be introduced~\cite[Theorem~2.4]{HAM18}.
We prove the following.
\begin{maintheorem}\label{thm:A}
There are finite contractible $2$-complexes $X_1,X_2$ with a common connected subcomplex $L$, each obtained from
$L$ by attaching two $2$-cells, with the following properties.
\begin{enumerate}[label=\textup{(\roman*)}]
\item No finite sequence of elementary expansions and collapses of dimension at most $3$ which leaves $L$ fixed
transforms $X_1$ into $X_2$.
\item $X_1$ can be transformed into $X_2$ by elementary expansions and collapses of dimension at most $4$ which leave $L$ fixed.
In particular, there is a simple-homotopy equivalence $X_1\to X_2$ which is the identity on $L$.
\end{enumerate}
In particular the relative generalized Andrews--Curtis conjecture is false, in both its strong and weak forms.
\end{maintheorem}

Recall that for a group $\Gamma$,
an \emph{Andrews--Curtis move} on $\Gamma^r$ consists of replacing an entry $w_i$
\begin{itemize}
\item by $w_i^{-1}$,
\item by $gw_ig^{-1}$ with $g\in\Gamma$, or
\item by $w_iw_j$ with $j\ne i$.
\end{itemize}    
Tuples are \emph{AC-equivalent} if they are joined by a finite sequence of such moves.

We now describe the counterexample. Let
\begin{equation}\label{eq:U}
U(x,y)=xyx^{-1}y^{-1}\,x\,y^{-1}x^{-1}yx ,
\end{equation}
and let
$$\cG=\pres{a,b}{U(a,b)=b}*\pres{c,d}{U(c,d)=d}.$$

We consider the pairs
\begin{equation}\label{eq:P}
P_1=(abc^{-1},\;bd^{-1}),\qquad P_2=(b,\;d).
\end{equation}
Let $L$ be the presentation $2$-complex of $\cG$.
It has one vertex, four $1$-cells and two $2$-cells.
The complex $X_i$ is obtained from $L$ by attaching two $2$-cells along the entries of $P_i$.
Write $F_k$ for the free group on $t_1,\dots,t_k$.
For a tuple $P=(v_1,\dots,v_r)$ of elements of $\Gamma$
we denote by $(P,t_1,\dots,t_k)$ the tuple $(v_1,\dots,v_r,t_1,\dots,t_k)$ of elements of $\Gamma*F_k$.
Homomorphisms are applied to tuples entry by entry.

\begin{maintheorem}\label{thm:B}
The pairs $P_1$ and $P_2$ each normally generate $\cG$. For every $k\ge0$ and every automorphism $\varphi$ of $\cG*F_k$ which is the identity
on $\cG$, the tuples $(P_1,t_1,\dots,t_k)$ and $\varphi(P_2,t_1,\dots,t_k)$ are not AC-equivalent in $\cG*F_k$.
\end{maintheorem}

Part (i) of Theorem~\ref{thm:A} follows from Theorem~\ref{thm:B} by Lemma~\ref{lem:def},
which translates $3$-deformations relative to $L$ into Andrews--Curtis moves.

The relative conjecture also fails for complexes with any given finitely presented fundamental group.
Let $L_0$ be a finite connected $2$-complex. Then parts (i) and (ii) of Theorem~\ref{thm:A} hold for $X_1\vee L_0$ and $X_2\vee L_0$ with the common subcomplex $L\vee L_0$, and $\pi_1(X_i\vee L_0)\cong\pi_1(L_0)$.
For part (i), note that the retraction $\cG*\pi_1(L_0)*F_k\to\cG*F_k$ maps moves to moves, and that every automorphism of $\cG*\pi_1(L_0)*F_k$ which is the identity on $\cG*\pi_1(L_0)$ induces an automorphism of $\cG*F_k$ which is the identity on $\cG$.
For part (ii), glue $L_0$ to all complexes of the deformation from $X_1$ to $X_2$.

The case $k=0$ of Theorem~\ref{thm:B} solves a problem of Borovik, Lubotzky and Myasnikov.
In~\cite{BLM} they proved that in a finite group $\Gamma$
two normally generating $r$-tuples are AC-equivalent
if and only if their images in $\Gamma^{\ab}$ are AC-equivalent,
for $r\geq\max(w(\Gamma),2)$, where $w(\Gamma)$ is the least number of elements which normally generate $\Gamma$.
They say that a group with this property satisfies the \emph{generalized Andrews--Curtis conjecture},
and pose the problem to find a group which does not.
Guyot \cite{Guyot} proved the property for all finitely generated soluble groups.

\begin{maincorollary}\label{cor:BLM}
The finitely presented group $\cG$ does not satisfy the generalized Andrews--Curtis conjecture of Borovik, Lubotzky and Myasnikov.
\end{maincorollary}

\begin{proof}
Since $\cG^{\ab}\cong\Z^2$ and $P_2$ normally generates $\cG$, we have $w(\cG)=2$.
The pairs $P_1$ and $P_2$ normally generate $\cG$, so their images in $\cG^{\ab}$ are bases of $\Z^2$.
Any two bases of $\Z^2$ are AC-equivalent, but $P_1$ and $P_2$ are not, by Theorem~\ref{thm:B} with $k=0$ and $\varphi=\mathrm{id}$.
\end{proof}

\begin{remark}
Both factors of $\cG$ are isomorphic to the group of the figure-eight knot.
With $w=a^{-1}bab^{-1}$ its usual presentation is $\pres{a,b}{wa=bw}$ (see \cite{Riley}),
and $wa(bw)^{-1}$ is a cyclic permutation of $U(a,b)b^{-1}$.
This fact is not needed in the proof.
\end{remark}

\begin{remark}
The complexes $X_1$ and $X_2$ are not counterexamples to the Andrews--Curtis conjecture:
both of them $3$-deform to a point if $L$ may be changed. For $X_2$ this is clear.
For $X_1$ one first removes the generators $c=ab$ and $d=b$.
Since $U(ab,b)=U(a,b)\,b$, the relators which remain are $U(a,b)b^{-1}$ and $U(a,b)$.
By Andrews--Curtis moves we can transform them into $b$ and $U(a,b)$, and then into $b$ and $a$.
\end{remark}

\subsection*{Idea of the proof of Theorem \ref{thm:B}}

Let $E_k=F(a,b,c,d,t_1,\ldots,t_k)$.
We consider the manifold with boundary $$\cM_k = \SO(3)\times D^2\times S^1 \times(\Sth)^k$$ and a parametrization
$\rho\colon \cM_k\to \Hom(E_k,\Sth)$ of nontrivial representations of the free group $E_k$ in $\Sth \subseteq \mathbb{H}$,
with the property that for all $\tau\in\partial \cM_k$,
the representation $\rho_\tau\colon E_k\to \Sth$ factors
through the quotient $E_k\to \cG * F_k$, giving a representation of $\cG * F_k$.

Each word $w\in E_k$ induces a map $W\colon \cM_k \to \Sth$.
Given a tuple $\bw = (w_1, \ldots , w_{k+2})$ of elements of $\cG * F_k$ we can
lift it to a tuple $\tilde{\bw}=(\tilde w_1,\dots,\tilde w_{k+2})$ of words in $E_k$.
The lift is not unique.
We consider the induced map $\bW\colon \cM_k\to (\Sth)^{k+2}$.
Let $\one=(1,\dots,1)\in(\Sth)^{k+2}$.
If $\bw$ normally generates $\cG*F_k$, then $\one$ is not in the image of $\partial\cM_k$ under $\bW$, because no $\rho_\tau$ is trivial.
Then every lift induces a map of pairs
\[
\bW\colon(\cM_k,\partial \cM_k)\to\big((\Sth)^{k+2},\,(\Sth)^{k+2}\smallsetminus\{\one\}\big),
\]
and we define
\[
\nu(\bw)=\deg_2(\bW)\in\Ft\qquad\text{(over the point $\one$),}
\]
the degree modulo $2$.
The value of $\nu(\bw)$ does not depend on the lift and so it is well defined.
Moreover $\nu(\bw)$ is invariant under AC-equivalence.
This is the invariant that distinguishes $P_1$ and $P_2$.

We now explain the construction of $\rho$ on $a,b,c,d$;
on the $t_i$ it is given by the last $k$ coordinates of $\tau$.
A representation of $\cG$ consists of a representation of each factor, and the two factors are isomorphic.
So it is enough to represent $\pres{a,b}{U(a,b)=b}$.
We find a circle of irreducible representations of this group in $\Sth$, and extend it to a disc of irreducible representations of $F(a,b)$:
for each $p\in D^2$ we have a pair $(A(p),B(p))$ of elements of $\Sth$ which do not commute, and $U(A(p),B(p))=B(p)$ if $p\in S^1$.
The group $\SO(3)=\Sth/\{\pm1\}$ acts on $\Sth$ by conjugation; we write $h(x)$ for the image of $x\in\Sth$ under $h\in\SO(3)$.
For $\tau=(h,p,q)\in\SO(3)\times D^2\times S^1=\cM_0$ we define $\rho_\tau$ by
\[
(a,b)\mapsto(A(p),B(p)),\qquad (c,d)\mapsto\big(h(A(q)),h(B(q))\big).
\]
So $p$ determines the representation of the first factor and $q$ that of the second one, which is twisted by $h$.
The relation $U(c,d)=d$ always holds, and $U(a,b)=b$ holds if $p\in S^1$, that is, if $\tau\in\partial\cM_0$.

To prove that $\nu(P_1,t_1,\dots,t_k)=1$ we show that
there is exactly one $\tau\in\cM_k$ with $\bW(\tau)=\one$,
and that the differential of $\bW$ is invertible at this point.
To prove that $\nu(\varphi(P_2,t_1,\dots,t_k))=0$ we note that
the first entry of $\varphi(P_2,t_1,\dots,t_k)$ is $b$, because $\varphi$ is the identity on $\cG$.
So we can choose a lift whose first word is $b$.
Since $\rho_\tau(b)=B(p)\neq 1$ for all $\tau$, the map induced by this lift does not take the value $\one$.

Families of representations into compact Lie groups were used before
to show that certain tuples do \emph{not} normally generate a group:
by Gerstenhaber and Rothaus \cite{GR} for equations over groups,
by Boyer \cite{Boyer} for proper powers in free products of two cyclic groups,
by Howie \cite{Howie} for free products of three cyclic groups,
by Chinyere and Howie \cite{CH} for one-relator products of three groups,
and by Sadofschi Costa \cite{SC20,SC25} and Piterman and Sadofschi Costa \cite{PSC} for group actions on contractible $2$-complexes.

\section{From deformations to moves}\label{sec:def}

Complexes are finite CW complexes.
For elementary expansions and collapses we refer to \cite[\S4]{Cohen} and \cite[p.~12]{HAM93a}.
A deformation \emph{leaves $L$ fixed}, or is \emph{relative to $L$}, if no cell of $L$ is added or removed.

Let $L$ be a finite connected $2$-complex and $\cG=\pi_1(L)$.
If $K$ is obtained by attaching $r$ two-cells to $L$,
then the attaching maps give an $r$-tuple of elements of $\cG$, each defined up to conjugation and inversion,
and we say that $K$ \emph{realizes} the tuple.

The following lemma bridging the geometric side to the algebraic side is folklore.
It is a relative version of a theorem of Wright \cite{Wright};
for $L$ a point see also \cite[Theorem~2.4, p.~22]{HAM93a}.
The geometric part of the general case is contained in the thesis of
K\"uhn \cite[Satz~2.2.2]{Kuehn} (see \cite[p.~33]{HAM18}).
K\"uhn also noted that the relative conjecture implies its algebraic form
for presentations in which some of the relators are fixed \cite[Satz~4.3.1 and Bemerkung~5.3.4]{Kuehn}.
See also the remarks in \cite[\S2.3, p.~30]{HAM18}.
A complete proof is contained in the accompanying formalization.

\begin{lemma}\label{lem:def}
Let $L$ be a finite connected $2$-complex and let $\cG=\pi_1(L)$.
Let $K_1,K_2$ be obtained from $L$ by attaching $r$ two-cells realizing $P_1,P_2\in\cG^r$.
If $K_1$ can be transformed into $K_2$ by a deformation of dimension at most $3$ relative to $L$,
then there are $k\ge0$ and an automorphism $\varphi$ of $\cG*F_k$, the identity on $\cG$,
such that $(P_1,t_1,\dots,t_k)$ and $\varphi(P_2,t_1,\dots,t_k)$ are AC-equivalent in $\cG*F_k$.
\end{lemma}

\section{Normal generation}

From now on $\cG$, $L$, $P_i$ and $X_i$ are as in the introduction.

\begin{lemma}\label{lem:gen}
The pairs $P_1$ and $P_2$ normally generate $\cG$, and the complexes $X_1$ and $X_2$ are contractible.
\end{lemma}

\begin{proof}
In the free group on $a,b$ we have $U(ab,b)=U(a,b)\,b$.
In $\cG/\ncl{P_1}$ we have $c=ab$ and $d=b$.
So the second relation gives $U(a,b)b=U(ab,b)=b$, and hence $U(a,b)=1$.
By the first relation $b=1$.
Then $a=U(a,1)=1$, and $c=d=1$.
In $\cG/\ncl{P_2}$ we have $b=d=1$, and the relations give $a=U(a,1)=1$ and $c=U(c,1)=1$.   
So $X_1$ and $X_2$ are simply connected.
They have one vertex, four $1$-cells and four $2$-cells.
Hence $\chi(X_i)=1$ and $H_2(X_i)=0$, and $X_i$ is contractible.
\end{proof}

\section{The invariant}\label{sec:inv}

\subsection*{Degrees modulo 2}
Let $M$ be a compact connected $n$-manifold, possibly with boundary, let $T$ be a closed connected $n$-manifold, and let $y\in T$.
A continuous map of pairs
\[
f\colon(M,\partial M)\to(T,T\smallsetminus\{y\})
\]
induces a homomorphism $f_*\colon H_n(M,\partial M;\Ft)\to H_n(T,T\smallsetminus\{y\};\Ft)$ between groups of order $2$.
We define $\deg_2(f)\in\Ft$ to be $1$ if $f_*\neq0$, and $0$ otherwise. It does not change under homotopies of maps of pairs. If $f$ is smooth near $f^{-1}(y)$ and its differential is invertible at these points, it is the number of points of $f^{-1}(y)$ modulo $2$. If $\partial M=\emptyset$ and $f$ is homotopic to a map which is not surjective, it is $0$. For closed manifolds see \cite{Milnor}.

\subsection*{The family of representations}
We write $\tr g=g+\overline{g}=2\re g$ for $g\in\Sth$.
Then $g^{-1}=\tr(g)-g$, and $\tr$ is invariant under conjugation.

Let $D^2\subset\R^2$ be the closed unit disc and $S^1$ its boundary. For $p=(p_1,p_2)\in D^2$ let
\begin{equation}\label{eq:su}
u(p)=\frac{\sqrt5\,p_2-1}2,\qquad s(p)=\frac{\sqrt5\,p_1}{2\sqrt{1-u(p)}} .
\end{equation}
Here $u(p)\le\frac{\sqrt5-1}2<1$. The numbers $s=s(p)$ and $u=u(p)$ determine $p$, since
\begin{equation}\label{eq:p}
p_1=\frac{2s\sqrt{1-u}}{\sqrt5},\qquad p_2=\frac{2u+1}{\sqrt5} .
\end{equation}
As $1-u-u^2=\frac54(1-p_2^2)$, we have
\begin{equation}\label{eq:disc}
1-u-u^2-s^2(1-u)=\tfrac54\big(1-|p|^2\big).
\end{equation}
So the left hand side is not negative, and it is $0$ if and only if $p\in S^1$. In particular
\[
s^2\le\frac{1-u-u^2}{1-u}=2+u-\frac1{1-u}<2+u .
\]
So we can define smooth maps $A,B\colon D^2\to\Sth$ by
\[
A(p)=\tfrac12\big(s+\sqrt{2+u-s^2}\,\qi+\sqrt{2-u}\,\qj\big),\qquad
B(p)=\tfrac12\big(s+\sqrt{2+u-s^2}\,\qi-\sqrt{2-u}\,\qj\big),
\]
where $s=s(p)$ and $u=u(p)$. The coefficients of $\qi$ and $\qj$ are not zero, so $A(p)$ and $B(p)$ do not commute. For $a=A(p)$ and $b=B(p)$ we have
\begin{equation}\label{eq:traces}
\tr a=\tr b=s,\qquad \tr ab^{-1}=u,\qquad \tr ab=\tr a\,\tr b-\tr ab^{-1}=s^2-u .
\end{equation}

The next lemma shows that the pairs $(A(q),B(q))$ with $q\in S^1$ satisfy the relations of the two factors of $\cG$.

\begin{lemma}\label{lem:circle}
If $q\in S^1$, then $U(A(q),B(q))=B(q)$.
\end{lemma}

\begin{proof}
Let $s=s(q)$, $u=u(q)$, $a=A(q)$ and $b=B(q)$. From \eqref{eq:traces} we obtain $a^2=sa-1$ and
\[
aba=\tr(ab)\,a-b^{-1}=(s^2-u)a+b-s,\qquad a^{-1}ba^{-1}=\tr(a^{-1}b)\,a^{-1}-b^{-1}=(u-1)s-ua+b ,
\]
and the same equations with $a$ and $b$ exchanged. Moreover $a^{-1}=s-a$, $a^{-2}=s^2-1-sa$ and $a^3=(s^2-1)a-s$, and the same for $b$. We compute the following elements, each one from the previous one; in the second and third line we use that $s^2(1-u)=1-u-u^2$, by \eqref{eq:disc}.
\begin{align*}
b^{-1}ab^{-1}&=(u-1)s+a-ub,\\
a^{-1}(b^{-1}ab^{-1})a^{-1}&=(u+1)s-ua-ub,\\
b(a^{-1}b^{-1}ab^{-1}a^{-1})b&=(u-1)s-ua+b,\\
a(ba^{-1}b^{-1}ab^{-1}a^{-1}b)a&=b.
\end{align*}
The last element is $U(a,b)$.
\end{proof}

For $k\ge0$ let
\[
E_k=F(a,b,c,d,t_1,\dots,t_k)\qquad\text{and}\qquad \pi\colon E_k\to\cG*F_k
\]
be the free group on these letters and the quotient map. We put
\[
\cM_0=\SO(3)\times D^2\times S^1,\qquad \cM_k=\cM_0\times(\Sth)^k,\qquad \dim \cM_k=3(k+2).
\]
The group $\SO(3)$ acts on $\Sth$ by automorphisms, which fix $1$ and rotate the space $\R^3$ of imaginary quaternions.
We define
\[
\rho\colon \cM_k\to\Hom(E_k,\Sth),\qquad \tau=(h,p,q,x_1,\dots,x_k)\mapsto\rho_\tau,
\]
with $\rho_\tau$ defined by
\begin{equation}\label{eq:family}
\begin{aligned}
\rho_\tau(a)&=A(p),&\quad \rho_\tau(c)&=h(A(q)),&\quad \rho_\tau(t_j)&=x_j ,\\
\rho_\tau(b)&=B(p),&\quad \rho_\tau(d)&=h(B(q)).
\end{aligned}
\end{equation}
By Lemma~\ref{lem:circle}, the relation $U(c,d)=d$ of $\cG$ holds for the images under $\rho_\tau$ for all $\tau\in\cM_k$, and the relation $U(a,b)=b$ holds if $p\in S^1$, that is, if $\tau\in\partial\cM_k$. Hence \emph{for $\tau\in\partial \cM_k$ the representation $\rho_\tau$ factors through $\cG*F_k$}, and we have a commutative diagram
\[
\begin{CD}
\partial \cM_k @>{\rho}>> \Hom(\cG*F_k,\Sth)\\
@VVV @VV{\pi^*}V\\
\cM_k @>{\rho}>> \Hom(E_k,\Sth).
\end{CD}
\]
For $\tau\in\partial\cM_k$ we also write $\rho_\tau$ for the representation $\cG*F_k\to\Sth$. No $\rho_\tau$ is trivial, since $\rho_\tau(a)\neq1$.

\subsection*{Definition of the invariant}
Each word $w\in E_k$ induces a smooth map $\cM_k\to\Sth$, $\tau\mapsto\rho_\tau(w)$. For $w\in\{a,b,c,d\}$ this map does not take the value $1$, since $A(p)$ and $B(p)$ do not commute for $p\in D^2$. So it is not surjective, and it is homotopic to the constant map $1$. A tuple $\tilde{\bw}=(\tilde w_1,\dots,\tilde w_{k+2})$ of words in $E_k$ induces a map between manifolds of the same dimension,
\[
\bW=(W_1,\dots,W_{k+2})\colon \cM_k\to(\Sth)^{k+2},\qquad W_i(\tau)=\rho_\tau(\tilde w_i).
\]
Let $\bw=(w_1,\dots,w_{k+2})\in(\cG*F_k)^{k+2}$. A \emph{lift} of $\bw$ is a tuple $\tilde{\bw}\in E_k^{k+2}$ with $\pi(\tilde w_i)=w_i$ for all $i$. By the commutative diagram above, $\rho_\tau(\tilde w_i)=\rho_\tau(w_i)$ for $\tau\in\partial \cM_k$. So the restriction of $\bW$ to $\partial \cM_k$ depends only on $\bw$; it is the map
\[
\partial \cM_k\to(\Sth)^{k+2},\qquad \tau\mapsto(\rho_\tau(w_1),\dots,\rho_\tau(w_{k+2})).
\]
We write $\one=(1,\dots,1)\in(\Sth)^{k+2}$, and call $\bw$ \emph{non-vanishing} if $\one$ is not in the image of this map. This holds if $\bw$ normally generates $\cG*F_k$, because no $\rho_\tau$ is trivial. If $\bw$ is non-vanishing, then every lift induces a map of pairs
\[
\bW\colon(\cM_k,\partial \cM_k)\to\big((\Sth)^{k+2},\,(\Sth)^{k+2}\smallsetminus\{\one\}\big),
\]
and we define
\[
\nu(\bw)=\deg_2(\bW)\in\Ft\qquad\text{(over the point $\one$).}
\]

\begin{proposition}\label{prop:lift}
Let $\bw\in(\cG*F_k)^{k+2}$ be non-vanishing. Then $\nu(\bw)$ does not depend on the lift $\tilde{\bw}$ of $\bw$.
\end{proposition}

\begin{proof}
It suffices to compare two lifts $\tilde{\bw}$, $\tilde{\bw}'$ which differ in one entry, say the $i$-th. Let $\bW,\bW'\colon \cM_k\to(\Sth)^{k+2}$ be the induced maps. They agree on $\partial \cM_k$. Let $\cN=\cM_0\cup_{\partial \cM_0}\cM_0$ be the double of $\cM_0$. Then $\bW$ and $\bW'$ define a map
\[
\hat{\bW}=\bW\cup \bW'\colon \cN\times(\Sth)^k\to(\Sth)^{k+2},\qquad \deg_2(\hat{\bW})=\deg_2(\bW)+\deg_2(\bW').
\]
Let $f\colon \cN\to\cM_0$ be the folding map. For $j\ne i$ we have $W_j=W'_j$, so $\hat W_j=W_j\circ(f\times\mathrm{id})$. Hence the product $(\hat W_j)_{j\neq i}$ of these $k+1$ components is the composition
\[
\cN\times(\Sth)^k\xrightarrow{\;f\times\mathrm{id}\;}\cM_0\times(\Sth)^k\xrightarrow{\;(W_j)_{j\neq i}\;}(\Sth)^{k+1}.
\]
We modify the second map by a homotopy. The homotopies from the maps induced by $a,b,c,d$ to the constant map $1$ give a homotopy from $(W_j)_{j\neq i}$ to the composition
\[
\cM_0\times(\Sth)^k\xrightarrow{\;\mathrm{pr}_2\;}(\Sth)^k\xrightarrow{\;\bV\;}(\Sth)^{k+1},
\]
where $\mathrm{pr}_2$ is the projection to the second factor and $\bV$ is the smooth map given by the words in $t_1,\dots,t_k$ which arise from the $\tilde w_j$, $j\neq i$, by deleting the letters $a,b,c,d$.
We compose this homotopy with $f\times\mathrm{id}$, and obtain a homotopy
\[
(\hat W_j)_{j\neq i}\simeq \bV\circ\mathrm{pr}_2\circ(f\times\mathrm{id})\colon \cN\times(\Sth)^k\to(\Sth)^{k+1},\qquad (m,x)\mapsto\bV(x).
\]
Because of the dimensions, the smooth map $\bV\colon(\Sth)^k\to(\Sth)^{k+1}$ cannot be surjective. Hence, if we keep the component $\hat W_i$ fixed, we see that $\hat{\bW}$ is homotopic to a map which is not surjective, and $\deg_2(\hat{\bW})=0$.
\end{proof}

\begin{proposition}\label{prop:moves}
Let $\bw$ and $\bw'$ be AC-equivalent in $\cG*F_k$.
If $\bw$ is non-vanishing, then so is $\bw'$, and $\nu(\bw)=\nu(\bw')$.
\end{proposition}

\begin{proof}
For $\tau\in\partial\cM_k$ the representation $\rho_\tau$ of $\cG*F_k$ maps
all entries of $\bw$ to $1$ if and only if its kernel contains their normal closure.
The entries of $\bw$ and $\bw'$ have the same normal closure, so the first statement follows.
For the second one we may assume that $\bw'$ arises from $\bw$ by one move. It lifts to a move from $\tilde{\bw}$ to $\tilde{\bw}'$.
Let $\bW,\bW'\colon \cM_k\to(\Sth)^{k+2}$ be the induced maps.
If the move is the inversion of an entry or the multiplication of an entry by another one,
then $\bW'=\theta\circ \bW$, where $\theta$ is a diffeomorphism of $(\Sth)^{k+2}$ with $\theta(\one)=\one$.
So $\deg_2(\bW')=\deg_2(\bW)$.

Let the move be the conjugation of the $i$-th entry by $\tilde g\in E_k$. We put $T=(\Sth)^{k+2}$ and $n=\dim T$, and consider the maps
\[
\Theta,\,\mathrm{pr}\colon T\times\Sth\to T,
\]
where $\Theta(x,z)$ is obtained from $x$ by conjugating the $i$-th coordinate by $z$, and $\mathrm{pr}(x,z)=x$.
Both are maps of pairs $(T,T\smallsetminus\{\one\})\times\Sth\to(T,T\smallsetminus\{\one\})$.
For the inclusion $j\colon T\to T\times\Sth$, $x\mapsto(x,1)$, we have $\Theta\circ j=\mathrm{pr}\circ j=\mathrm{id}$.
Since $H_m(T,T\smallsetminus\{\one\};\Ft)=0$ for $m<n$, by the K\"unneth formula $j$ induces an isomorphism
\[
H_n(T,T\smallsetminus\{\one\};\Ft)\to H_n((T,T\smallsetminus\{\one\})\times\Sth;\Ft).
\]
So $\Theta$ and $\mathrm{pr}$ induce the same homomorphism on $H_n$.
Let $g\colon\cM_k\to\Sth$ be the map $\tau\mapsto\rho_\tau(\tilde g)$.
Then $\bW'=\Theta\circ(\bW,g)$ and $\bW=\mathrm{pr}\circ(\bW,g)$. Hence $\deg_2(\bW')=\deg_2(\bW)$.
\end{proof}

\section{The values}

\begin{proposition}\label{prop:values}
Let $k\ge0$, and let $\varphi$ be an automorphism of $\cG*F_k$ which is the identity on $\cG$.
The tuples $(P_1,t_1,\dots,t_k)$ and $\varphi(P_2,t_1,\dots,t_k)$ are non-vanishing, and
\[
\nu(P_1,t_1,\dots,t_k)=1,\qquad \nu(\varphi(P_2,t_1,\dots,t_k))=0 .
\]
\end{proposition}

\begin{proof}
By Lemma~\ref{lem:gen}, both tuples normally generate $\cG*F_k$, so they are non-vanishing.

\emph{The tuple $\varphi(P_2,t_1,\dots,t_k)$.} Its first entry is $\varphi(b)=b$. So it has a lift whose first word is $b$. As $\rho_\tau(b)\neq1$ for all $\tau\in\cM_k$, the induced map does not take the value $\one$, and $\nu(\varphi(P_2,t_1,\dots,t_k))=0$.

\emph{The tuple $(P_1,t_1,\dots,t_k)$.} Let $\bW\colon\cM_0\to(\Sth)^2$ be the map induced by the lift $(abc^{-1},bd^{-1})$ of $P_1$. The lift $(abc^{-1},bd^{-1},t_1,\dots,t_k)$ induces the map
\[
\bW\times\mathrm{id}\colon\cM_0\times(\Sth)^k\to(\Sth)^2\times(\Sth)^k .
\]
So it suffices to show that $\bW$ takes the value $\one$ at exactly one point, that this point is in the interior of $\cM_0$, and that the differential of $\bW$ is invertible there.

\emph{There is exactly one zero.} For $\tau=(h,p,q)\in\cM_0$ we write $a,b,c,d$ also for the images of these letters under $\rho_\tau$. We have $\bW(\tau)=\one$ if and only if
\begin{equation}\label{eq:zero}
c=ab\qquad\text{and}\qquad d=b .
\end{equation}
Let $\tau=(h,p,q)$ be a solution, and let $s=s(p)$ and $u=u(p)$. We apply \eqref{eq:traces} to $a,b$ and to $c,d$. By \eqref{eq:zero},
\[
\tr d=\tr b=s,\qquad \tr c=\tr ab=s^2-u,\qquad \tr cd^{-1}=\tr a=s .
\]
Since $\tr c=\tr d=s(q)$ and $\tr cd^{-1}=u(q)$, it follows that $u=s^2-s$ and $s(q)=u(q)=s$. So $s<1$, and as $q\in S^1$, equation \eqref{eq:disc} for $q$ gives
\begin{equation}\label{eq:cubic}
s^3-2s^2-s+1=0 .
\end{equation}
The left hand side has the values $-1,1,-1,-1,7$ at $s=-1,0,1,2,3$. So \eqref{eq:cubic} has one solution in each of the intervals $(-1,0)$, $(0,1)$ and $(2,3)$. For $u=s^2-s$ we obtain from \eqref{eq:cubic} that
\[
s^2(1-u)-(1-u-u^2)=-s^3+3s^2-s-1=s(s-2).
\]
This has to be at most $0$, by \eqref{eq:disc} for $p$. So $s$ is the solution in $(0,1)$.

Conversely, let $s$ be this solution. We define $p$ by \eqref{eq:p} with $u=s^2-s$, and $q$ by the same formulas with $u=s$. In both cases $u<1$, so \eqref{eq:su} and \eqref{eq:disc} hold. Hence $|p|<1$, since $s(s-2)<0$, and $|q|=1$ by \eqref{eq:cubic}. Let $a=A(p)$ and $b=B(p)$. By \eqref{eq:traces} we have
\[
\tr ab=s=\tr A(q),\qquad \tr b=s=\tr B(q),\qquad \tr (ab)b^{-1}=s=\tr A(q)B(q)^{-1}.
\]
Hence the imaginary parts of the elements of the two pairs have the same lengths and the same scalar product, and in both cases they are linearly independent. So there is exactly one $h\in\SO(3)$ with $h(A(q))=ab$ and $h(B(q))=b$. Therefore \eqref{eq:zero} has exactly one solution, and it lies in the interior of $\cM_0$.

\emph{The differential is invertible.} Let $v$ be a tangent vector of $\cM_0$ at the solution in the kernel of the differential of $\bW$.
We choose a smooth curve in $\cM_0$ through the solution with velocity $v$, and denote derivatives along the curve at this point by a dot.
By \eqref{eq:zero} we have $\dot a b+a\dot b=\dot c$ and $\dot b=\dot d$. At the solution $(s(p),u(p))=(s,u)$ and $(s(q),u(q))=(s,s)$; let $(\dot s,\dot u)$ and $(\dot s_1,\dot u_1)$ be the derivatives of these pairs. By \eqref{eq:traces}, the derivatives of $\tr d$, $\tr c$ and $\tr cd^{-1}$ give
\[
\dot s_1=\dot s,\qquad \dot s_1=2s\dot s-\dot u,\qquad \dot u_1=\dot s .
\]
So $(\dot s_1,\dot u_1)=(\dot s,\dot s)$. By \eqref{eq:disc} the function $(x,y)\mapsto x^2(1-y)-(1-y-y^2)$ vanishes at $(s(q),u(q))$ for all $q\in S^1$. So its derivative at $(s,s)$ in the direction $(\dot s,\dot s)$ is $0$.
For $y=x$ this function is $-(x^3-2x^2-x+1)$, and its derivative at $x=s$ is not $0$, because the equation \eqref{eq:cubic} has three different solutions.
Hence $\dot s=0$, and then $\dot u=\dot s_1=\dot u_1=0$. By \eqref{eq:p} we have $\dot p=0$ and $\dot q=0$. Hence $\dot a=\dot b=0$, and $\dot c=\dot a b+a\dot b=0$ and $\dot d=\dot b=0$. As the imaginary parts of $c$ and $d$ are linearly independent, this implies that the derivative of $h$ is $0$, too. So the differential of $\bW$ is injective, and hence invertible.
\end{proof}

\section{Proofs of the theorems}

\begin{proof}[Proof of Theorem~\ref{thm:B}]
The first statement is Lemma~\ref{lem:gen}. The second one follows from Propositions~\ref{prop:moves} and~\ref{prop:values}.
\end{proof}

\begin{proof}[Proof of Theorem~\ref{thm:A}]
By Lemma~\ref{lem:gen}, the complexes $X_1$ and $X_2$ are contractible.

(i) The complex $X_i$ is obtained from $L$ by attaching two $2$-cells, which realize $P_i$, and $\pi_1(L)=\cG$. So part (i) follows from Lemma~\ref{lem:def} and Theorem~\ref{thm:B}.

(ii) As $X_2$ is contractible, the inclusion $L\to X_2$ extends to a map $f\colon X_1\to X_2$. It is a homotopy equivalence and the identity on $L$, and it is simple, because the Whitehead group of the trivial group is $0$; see \cite[(11.1) and (22.2)]{Cohen}. Wall's theorem \cite{Wall} implies that a simple-homotopy equivalence of $2$-complexes which is the identity on $L$ is homotopic relative to $L$ to a $4$-deformation which leaves $L$ fixed; see \cite[(63) and footnote~41, pp.~45--46]{HAM93a} and \cite[Satz~5.1.1]{Kuehn}.
\end{proof}

\section*{Formal verification}

Theorems~\ref{thm:A} and~\ref{thm:B}, Corollary~\ref{cor:BLM} and Lemma~\ref{lem:def} have been formalized and proved in Lean~4 \cite{RelAClean},
using the libraries Mathlib~\cite{Mathlib} and Tau Ceti~\cite{TauCeti}.
The proof uses only the standard axioms of Lean.
Two separate files, which depend only on Mathlib, contain the statements of the theorems and of the corollary, and all definitions needed to read them.
That the proofs are proofs of these statements was checked with Lean's comparator.
For Theorem~\ref{thm:A}, finite CW complexes with a fixed subcomplex $L$ and elementary expansions relative to $L$ were defined,
starting from the CW complexes of Mathlib; characteristic maps may change during a deformation.
The formal statement of Theorem~\ref{thm:A} does not include the two consequences which begin with ``In particular''.
The statement on the complexes $X_i\vee L_0$ in the introduction has not been formalized either.

The formal proof differs from the one given here in some points.
It uses $\Sth$ in place of $\SO(3)$ and $\R^2$ in place of the disc $D^2$.
Then the map defined by $(P_1,t_1,\dots,t_k)$ has two zeros and its degree is $\pm2$, so integral coefficients are used;
the invariant only records whether the induced map on local homology is zero.
At the zeros local injectivity and invariance of domain are used in place of the differential.
The formal proof of part (ii) of Theorem~\ref{thm:A} does not use Whitehead torsion or Wall's theorem;
it constructs a deformation of dimension $4$ relative to $L$.
The contractibility of $X_1$ and $X_2$ is proved by explicit homotopies, without homology.

\section*{Use of AI}

The mathematics in this paper was developed with Claude (Claude Opus 5.6), an AI model made by Anthropic,
used through Claude Code in a research project directed by the author.
The invariant, the example and the proofs were found by Claude,
which also wrote the first version of the text.
The main results and arguments were formalized in Lean~4 by Claude.
The author takes full responsibility for the content.

\bibliographystyle{alpha}
\bibliography{refs}
\end{document}